\documentclass[12pt,reqno]{amsart}
\usepackage[T1]{fontenc}
\usepackage[margin=1in]{geometry}
\usepackage{amsmath,amssymb,amsthm}
\usepackage{microtype}
\usepackage[hidelinks]{hyperref}

\newtheorem{theorem}{Theorem}[section]
\newtheorem{corollary}[theorem]{Corollary}
\newtheorem{lemma}[theorem]{Lemma}

\DeclareMathOperator{\Irr}{Irr}
\DeclareMathOperator{\cod}{cod}
\DeclareMathOperator{\lcm}{lcm}
\newcommand{\Div}{\mathcal D}
\numberwithin{equation}{section}

\title[Codegree sets and solvability]{Character codegree sets do not determine solvability}
\author[F. Bian]{Fang Bian}
\address{Faculty of Mathematics and Statistics, Hubei University, 368 Youyi Avenue, Wuchang District, Wuhan, Hubei 430062, China}
\email{bianfang1998@hotmail.com}

\author[Y. Yang]{Yong Yang}
\address{Department of Mathematics, Texas State University, San Marcos, TX 78666, USA}
\email{yang@txstate.edu}
\date{}

\begin{document}

\begin{abstract}
We show that character codegree sets do not determine solvability, even among
groups of the same order. More generally, for every finite group $K$ of order at least $3$, we
construct a group $G$ having $K$ as a quotient and an abelian group $H$ such
that $|G|=|H|$ and $\cod(G)=\cod(H)$. Their common codegree set is also the
codegree set of a cyclic group.
\end{abstract}

\maketitle

\section{Introduction}

All groups are finite. Navarro showed that neither the set of irreducible
character degrees~\cite{Navarro2015} nor the set of conjugacy class
sizes~\cite{Navarro2014} determines solvability. These results naturally
suggest the analogous question for character codegrees.

Let $\Irr(G)$ denote the set of irreducible complex characters of $G$.
For $\chi\in\Irr(G)$, set
\[
  \cod(\chi)=\frac{|G:\ker\chi|}{\chi(1)},
  \qquad
  \cod(G)=\{\cod(\chi):\chi\in\Irr(G)\};
\]
see~\cite{QianWangWei2007}. Qian asked in~\cite[Problem~7.5]{Qian2023}
whether $H$ must be solvable whenever $\cod(H)=\cod(G)$ for some solvable
group $G$, and proposed the special case in which $G$ is abelian as
\cite[Conjecture~7.4]{Qian2023}.

We answer the solvability question negatively and disprove the conjecture.
The following theorem gives a uniform construction. For a positive integer
$n$, write $C_n$ for the cyclic group of order $n$ and $\Div(n)$ for the set
of positive divisors of $n$. If $\lambda\in\Irr(C_n)$, then $\lambda$ is
linear and
\[
  \cod(\lambda)=|C_n:\ker\lambda|=|\operatorname{Im}\lambda|,
\]
which is the order of $\lambda$ in the dual group $\Irr(C_n)$. Since
$\Irr(C_n)\cong C_n$, it follows that
\[
  \cod(C_n)=\Div(n).
\]
For a positive integer $r$ and a group $K$ of order $n$, write
\[
  C_r\wr K=(C_r)^n\rtimes K
\]
for the regular wreath product. The $n$ direct factors are indexed by the
elements of $K$, and $K$ permutes these factors by left multiplication.

\begin{theorem}\label{thm:main}
Let $K$ be a group of order $n\ge3$, let $r$ be the product of the distinct
prime divisors of $n$, and set $m=r^{n-1}$. If
\[
  G=(C_r\wr K)\times C_m,
\]
then
\[
  \cod(G)=\Div(m^2)=\cod(C_{m^2}).
\]
\end{theorem}

Thus a group with the same codegree set as a cyclic group may have any
finite group of order at least $3$ as a quotient.

The construction also gives a same-order strengthening.

\begin{corollary}\label{cor:quotient}
Let $K$ be a group of order $n\ge3$, and let $r$ and $m$ be as in
Theorem~\ref{thm:main}. Then
\[
  G=(C_r\wr K)\times C_m
  \qquad\text{and}\qquad
  H=C_{m^2}\times C_{rn}
\]
have the same order, $K$ is a quotient of $G$, and $H$ is abelian. Moreover,
\[
  \cod(G)=\cod(H)=\Div(m^2)=\cod(C_{m^2}).
\]
\end{corollary}

Taking $K$ to be nonsolvable gives a nonsolvable group $G$ with the same
codegree set as the abelian group $H$; moreover, $|G|=|H|$. Thus neither the
codegree set nor the pair consisting of the order and the codegree set
determines solvability.

The groups in Theorem~\ref{thm:main} are large because the construction uses
the regular action. The exponent $n-1$ in $m=r^{n-1}$ comes from bounding the
orders of images defined by at most $t-1$ character ratios, where $t\le n$
is an orbit length. The regular action makes the argument uniform; no
minimality is intended. It would be interesting to determine the smallest
order of a solvable group and a nonsolvable group with the same codegree set.

\section{Proof of the main theorem}

We use standard character theory as in~\cite{Isaacs2006}. For a group $G$,
write $\exp(G)$ for its exponent. If $\chi\in\Irr(G)$, let $Z_\chi$ be the
preimage in $G$ of the center of $G/\ker\chi$, and set
\[
  z_\chi=|Z_\chi:\ker\chi|.
\]
By Schur's lemma, the elements of $Z_\chi$ are exactly those represented by
scalar matrices in a representation affording $\chi$. Thus
$Z_\chi/\ker\chi$ is isomorphic to the scalar subgroup, which is cyclic.

\begin{lemma}\label{lem:cyclic}
Let $\chi\in\Irr(G)$, let $\mu\in\Irr(C_m)$, and let
$d=|C_m:\ker\mu|$ be the order of $\mu$. Then
\[
  \cod(\chi\otimes\mu)
  =\frac{\cod(\chi)d}{\gcd(z_\chi,d)}
  =\frac{|G:Z_\chi|}{\chi(1)}\lcm(z_\chi,d).
\]
\end{lemma}

\begin{proof}
Factor out $\ker\chi$ and $\ker\mu$. A pair lies in the kernel of the
tensor product precisely when the two images are inverse scalars. The scalar
images are finite subgroups of $\mathbb C^\times$ of orders $z_\chi$ and $d$,
so their intersection has order $\gcd(z_\chi,d)$. This is the order of the
kernel after the two original kernels have been factored out. Therefore
\[
  \cod(\chi\otimes\mu)
  =\frac{|G:\ker\chi|d}{\chi(1)\gcd(z_\chi,d)}.
\]
The second equality follows from
\[
  \cod(\chi)=\frac{z_\chi|G:Z_\chi|}{\chi(1)}.\qedhere
\]
\end{proof}

\begin{proof}[Proof of Theorem~\ref{thm:main}]
Let $B=(C_r)^n$ and $W=B\rtimes K$, so $G=W\times C_m$. For a prime $p$
and a positive integer $x$, let $v_p(x)$ denote the exponent of $p$ in $x$.

We first prove
\[
  \cod(G)\subseteq\Div(m^2).
\]
Let $\chi\in\Irr(W)$ and let $\mu\in\Irr(C_m)$ have order $d$. We shall
write the codegree of $\chi\otimes\mu$ in a form whose factors can be
controlled separately.

Since $B$ is abelian, Clifford theory gives
\[
  \chi_B=e(\lambda_1+\cdots+\lambda_t),
  \qquad
  \chi(1)=et,
\]
where $e$ is a positive integer and $\lambda_1,\ldots,\lambda_t$ are the
distinct members of one $K$-orbit in $\Irr(B)$. If $I$ is the stabilizer
of $\lambda_1$ in $K$ and $a=|I|$, then $ta=n$. Set
\[
  q=|B:B\cap Z_\chi|,
  \qquad
  j=|BZ_\chi:B|.
\]
Since
\[
  |BZ_\chi:Z_\chi|=|B:B\cap Z_\chi|=q,
  \qquad
  |W:BZ_\chi|=\frac{n}{j},
\]
we have
\[
  |W:Z_\chi|=\frac{nq}{j}.
\]
Using $n=ta$ and $\chi(1)=et$, this gives
\[
  \frac{|W:Z_\chi|}{\chi(1)}
  =\frac{qa}{ej}.
\]
Hence Lemma~\ref{lem:cyclic} yields
\begin{equation}\label{eq:mainformula}
  \cod(\chi\otimes\mu)
  =\frac{qa\,\lcm(z_\chi,d)}{ej}.
\end{equation}
We now show that $qa\mid m$ and $z_\chi,d\mid m$. It will then follow that
$\lcm(z_\chi,d)\mid m$, and since the quantity in
\eqref{eq:mainformula} is an integer, it divides $m^2$.

Recall that $m=r^{n-1}$ and that $r$ is the product of the distinct prime
divisors of $n$. Thus, for every $p\mid n$,
\[
  v_p(rn)=1+v_p(n)\le n-1=v_p(m),
\]
so $rn\mid m$. Since $W/B\cong K$ and $B$ has exponent $r$,
\[
  \exp(W)\mid r\exp(K)\mid rn\mid m.
\]
As $Z_\chi/\ker\chi$ is cyclic of order $z_\chi$ in $W/\ker\chi$,
\begin{equation}\label{eq:zdivides}
  z_\chi\mid \exp(W)\mid m.
\end{equation}
Also $d\mid m$, since $d$ is the order of a character of $C_m$.

It remains to prove $qa\mid m$. If $t=1$, then
$\chi_B=e\lambda_1$, so every element of $B$ acts as a scalar. Hence
$B\le Z_\chi$ and $q=1$. Suppose that $t>1$. For $b\in B$, its image under
a representation affording $\chi$ is scalar exactly when
$\lambda_1(b)=\cdots=\lambda_t(b)$. Hence the homomorphism
\[
  B\longrightarrow (\mu_r)^{t-1},\qquad
  b\longmapsto
  \bigl(\lambda_2(b)\lambda_1(b)^{-1},\ldots,
        \lambda_t(b)\lambda_1(b)^{-1}\bigr)
\]
has kernel $B\cap Z_\chi$. Thus $q\mid r^{t-1}$ in all cases. Since
$a\mid n$, every prime divisor of $a$ divides $r$, and $v_p(a)\le a-1$.
Therefore, for each $p\mid n$,
\[
  v_p(qa)\le t-1+v_p(a)
  \le t+a-2\le ta-1=n-1,
\]
where
\[
  ta-1-(t+a-2)=(t-1)(a-1)\ge0.
\]
Hence
\begin{equation}\label{eq:qadivides}
  qa\mid m.
\end{equation}

By \eqref{eq:mainformula}, \eqref{eq:zdivides}, and
\eqref{eq:qadivides}, every codegree of $G$ divides $m^2$. Consequently,
\[
  \cod(G)\subseteq\Div(m^2).
\]

It remains to prove the reverse inclusion
\[
  \Div(m^2)\subseteq\cod(G).
\]
Let $u\mid m^2$. If $u\mid m$, choose a linear character
$\mu\in\Irr(C_m)$ of order $u$. Then
\[
  \cod(1_W\otimes\mu)=u.
\]
Thus we may assume that $u\nmid m$.

Write the $p$-parts of $u$ according to whether their exponents exceed
$n-1$. Set
\[
  s=\prod_{\substack{p\mid r\\ v_p(u)>n-1}}p,
  \qquad
  d=\frac{u}{s^{n-1}}.
\]
Since $u\nmid m=r^{n-1}$, we have $s>1$. Moreover, $u\mid m^2=r^{2n-2}$,
so for every $p\mid r$,
\[
  v_p(d)=
  \begin{cases}
    v_p(u)-(n-1),& p\mid s,\\
    v_p(u),& p\nmid s.
  \end{cases}
\]
Hence $0\le v_p(d)\le n-1$ for every $p\mid r$, and
$v_p(d)\ge1$ whenever $p\mid s$. Therefore
\begin{equation}\label{eq:sd}
  d\mid m,
  \qquad
  s\mid d.
\end{equation}

We now construct a character of $W$ contributing the extra factor
$s^{n-1}$. Choose $\lambda_s\in\Irr(B)$ whose restriction to the coordinate
indexed by the identity element of $K$ has order $s$, and which is trivial on
every other coordinate. Since $K$ acts regularly on the coordinates,
$\operatorname{Stab}_K(\lambda_s)=1$. Hence
\[
  \theta_s=\lambda_s^W\in\Irr(W),
  \qquad \theta_s(1)=n.
\]
The conjugates of $\lambda_s$ are supported on the $n$ different coordinates,
so
\[
  B\cap\ker\theta_s=\bigcap_{k\in K}\ker(\lambda_s^k),
  \qquad
  |B:B\cap\ker\theta_s|=s^n.
\]
If an element of $W$ has nontrivial image in $K=W/B$, its matrix in the
induced representation has a nontrivial permutation part and therefore cannot
be the identity. Thus $\ker\theta_s\le B$, and hence
\[
  |W:\ker\theta_s|=ns^n.
\]
Since $\theta_s(1)=n$,
\[
  \cod(\theta_s)=s^n.
\]
Moreover, an element acts as a scalar only if its permutation part is trivial,
so it lies in $B$; there all diagonal entries must be equal. Hence the scalar
subgroup has order $s$, and therefore
\begin{equation}\label{eq:theta}
  \cod(\theta_s)=s^n,
  \qquad
  z_{\theta_s}=s.
\end{equation}

By \eqref{eq:sd}, choose $\mu\in\Irr(C_m)$ of order $d$. Since $s\mid d$,
Lemma~\ref{lem:cyclic} and \eqref{eq:theta} give
\[
  \cod(\theta_s\otimes\mu)
  =\frac{\cod(\theta_s)d}{\gcd(z_{\theta_s},d)}
  =\frac{s^nd}{s}
  =s^{n-1}d
  =u.
\]
Thus $u\in\cod(G)$. Since $u$ was arbitrary,
\[
  \Div(m^2)\subseteq\cod(G).\qedhere
\]
\end{proof}

\begin{proof}[Proof of Corollary~\ref{cor:quotient}]
As in the proof above, $rn\mid m$. Hence
\[
  \exp(H)=\lcm(m^2,rn)=m^2.
\]
Since the codegrees of a finite abelian group are precisely the orders of the
characters in its dual group,
\[
  \cod(H)=\Div(m^2)=\cod(G).
\]
Also $m=r^{n-1}$, so $rm=r^n$, and therefore
\[
  |H|=rn\,m^2=n(rm)m=nr^nm=|G|.
\]
Finally, projection of $C_r\wr K$ onto its top group shows that $K$ is a
quotient of $G$.\qedhere
\end{proof}

\section*{Acknowledgments}

Yong Yang was partially supported by the Simons Foundation (Award No.~918096).

OpenAI's ChatGPT was used for mathematical exploration and editorial assistance. The authors checked the final arguments and are responsible for the contents of the paper.

\section*{Disclosure Statement}
The authors report no conflict of interest.

\section*{Data Availability Statement}
No data were used in this work.

\end{document}